\documentclass[10pt]{amsart}
\usepackage{amsmath,amssymb,amsthm,mathtools}
\usepackage{booktabs}
\usepackage[hidelinks]{hyperref}
\allowdisplaybreaks
\hypersetup{pdftitle={Extended Turan Stability of Bessel Polynomials via Wronskians and Generalized Gamma Convolutions},pdfauthor={Tony Newton and Jiang Zeng},pdfsubject={Research article}}
\numberwithin{equation}{section}
\newtheorem{theorem}{Theorem}[section]
\newtheorem{lemma}[theorem]{Lemma}

\newtheorem{corollary}[theorem]{Corollary}
\newtheorem{remark}[theorem]{Remark}
\newcommand{\B}{\mathcal B}
\newcommand{\D}{\mathcal D}
\newcommand{\E}{\mathbb E}
\newcommand{\R}{\mathbb R}
\newcommand{\C}{\mathbb C}

\DeclareMathOperator{\Rea}{Re}
\DeclareMathOperator{\Ima}{Im}
\DeclareMathOperator{\Beta}{Beta}
\DeclareMathOperator{\sech}{sech}
\title[Extended Bessel--Tur\'an stability]{Extended Tur\'an Stability of Bessel Polynomials
via Wronskians and Generalized Gamma Convolutions}
\author{Tony Newton}
\address{Newton Astro Labs, United Kingdom}
\email{tony.newton79@gmail.com}
\author{Jiang Zeng}
\address{College of Mathematics and Physics, Wenzhou University, Wenzhou 325035, China}
\address{Universit\'e Claude Bernard Lyon 1, Institut Camille Jordan (CNRS UMR 5208), France}
\email{zeng@math.univ-lyon1.fr}
\date{}

\begin{document}
\begin{abstract}
We settle Conjecture~4.5 of Chasse, Grabarek and Visontai (2015)
on the weak Hurwitz stability of extended Tur\'an expressions of
Bessel polynomials. After removal of the prescribed zero at the origin,
every such expression is strictly Hurwitz stable; more precisely, all
its nonzero zeros lie in the open disk $|x+1|<1$. We give two proofs:
a differential-algebraic proof based on an explicit positive Wronskian
and a root-counting homotopy, and a probabilistic proof via multiplicative
closure of generalized gamma convolutions. We also obtain an explicit
positive Thorin density, a quantitative modulus inequality, and a
nonvanishing theorem for modified-Bessel integrals of arbitrary real
order and every integrable power of the hyperbolic sine. Further results
include a locally uniform large-order limit and a Stieltjes moment
representation yielding strong Tur\'an stability.
\end{abstract}
\maketitle

\section{Introduction and main results}

The Bessel polynomials introduced by Krall and Frink \cite{KrallFrink}
have a rich zero theory; see Grosswald \cite{Grosswald}. Here we study
complex zeros of alternating products of consecutive members of the
family, rather than zeros of individual polynomials or real-variable
Tur\'an inequalities for Bessel functions \cite{BariczPonnusamy,Baricz}.
For $n\geq0$, write the classical Bessel and reverse Bessel polynomials
as
\[
 Y_n(x)=\sum_{k=0}^n\frac{(n+k)!}{2^k k!(n-k)!}x^k,
 \qquad
 \theta_n(w)=w^nY_n(1/w).
\]
For nonnegative integers $m,r$, define
\begin{equation}\label{eq:def}
 \B_{m,r}(x)=
 \sum_{j=0}^{2r}\frac{(-1)^j}{j!(2r-j)!}
 Y_{m+j}(x)Y_{m+2r-j}(x),
 \qquad
 P_{m,r}(w)=r!w^{2m+2r}\B_{m,r}(1/w).
\end{equation}
The polynomial $\B_{m,r}$ differs by the sign $(-1)^r$ from the extended
Tur\'an expression of Chasse, Grabarek and Visontai
\cite[Eq.~(14)]{CGV}. Their Conjecture~4.5 asserts that this
expression has no zero in the open right half-plane for every
starting index and every positive order. Shi \cite{Shi} settles the
corresponding Bell and Laguerre conjectures.

We develop two complementary approaches. The first uses a diagonal
recurrence and a third-order differential equation to evaluate a
Wronskian explicitly; its positivity prevents imaginary-axis crossings
in a polynomial homotopy. The second begins with a product integral
for modified Bessel functions, leading to a product of independent
inverse-gamma and inverse-beta variables. Bondesson's multiplicative
closure theorem for generalized gamma convolutions \cite{Bondesson}
then yields a probabilistic proof of stability. This approach is
related to the study of Bessel-function quotients and infinite divisibility
\cite{Ismail,IsmailKelker}.
The preliminary investigations in \cite{Zeng} provided the
product-integral representation and diagonal recurrence. Here their
combination with the Wronskian and probabilistic methods gives
an all-degree theorem with an explicit zero region. Neither proof
of the conjecture relies on finite verification or asymptotic estimates.
In particular, our zero localization is stronger than the original
half-plane conjecture: the nonzero zeros lie in a fixed disk, independently
of both the starting index and the order of the Tur\'an expression.

\begin{samepage}
\begin{theorem}[Extended Bessel--Tur\'an stability]\label{thm:main}
For every $m,r\geq0$, the polynomial $P_{m,r}$ is monic of degree
$d=2m+r$, with
\begin{equation}\label{eq:p0}
 P_{m,r}(0)=\frac{(2m+2r)!(2m)!}{(m+r)!4^m m!}>0.
\end{equation}
The zero of $\B_{m,r}$ at the origin has exactly multiplicity $r$
(with multiplicity zero meaning nonvanishing). Every zero $\alpha$
of $P_{m,r}$ satisfies
\begin{equation}\label{eq:gap}
\Rea\alpha<-\tfrac12.
\end{equation}
Consequently, every nonzero zero $x$ of $\B_{m,r}$ satisfies
\begin{equation}\label{eq:disk}
 |x+1|<1.
\end{equation}
In particular, $x^{-r}\B_{m,r}(x)$ is strictly Hurwitz stable, and
Conjecture~4.5 of \cite{CGV} follows.
\end{theorem}
\end{samepage}

The main algebraic identity behind this theorem is as follows.
Let $N=m+r$, and introduce the monic polynomial
\begin{equation}\label{eq:S}
 S_{N,r}(z)=\sum_{k=0}^{N}
 \frac{(N+k)!}{(N-k)!}\frac{(r+\tfrac12)_k}{k!}\,z^{N-k}.
\end{equation}
All its coefficients are strictly positive. Here $(b)_k$ denotes
the rising factorial.

\begin{theorem}[Positive Wronskian identity]\label{thm:W}
With $P=P_{m,r}$ and $N=m+r$,
\begin{align}
 &4P(w)P(-w)-P'(w)P(-w)-P(w)P'(-w)\notag\\
 &\hspace{35mm}=4(-1)^m w^{2m}S_{N,r}(-w^2).
 \label{eq:Wr}
\end{align}
In particular, for $y\in\R\setminus\{0\}$,
\begin{equation}\label{eq:logderivative}
 2-\Rea\frac{P'(iy)}{P(iy)}
 =\frac{2y^{2m}S_{N,r}(y^2)}{|P(iy)|^2}>0.
\end{equation}
\end{theorem}

In \eqref{eq:Wr}, $P'(-w)$ means that the derivative polynomial
is evaluated at $-w$; it is not the derivative of the composite
$P(-w)$ with respect to $w$. Theorem~\ref{thm:W} first gives
nonvanishing on the imaginary axis, and then a barrier to a
root crossing along a homotopy. After strict stability has been
proved, \eqref{eq:logderivative} also implies the stronger
half-plane bound \eqref{eq:gap}.

\section{The diagonal recurrence and a differential equation}\label{sec:diag}

\subsection{The exact order at the origin}
The coefficient of $x^k$ in $Y_n(x)$ is the value at $n$ of
\[
 c_k(n)=\frac{(n-k+1)_{2k}}{2^k k!},
\]
a polynomial of degree $2k$ (it vanishes for $0\leq n<k$).
For fixed $k$, the coefficient of $x^k$ in
$Y_{m+j}(x)Y_{m+2r-j}(x)$ is
\[
 R_k(j)=\sum_{\ell=0}^k c_\ell(m+j)c_{k-\ell}(m+2r-j).
\]
Its degree as a polynomial of $j$ is at most $2k$.
Equation \eqref{eq:def} is a divided forward difference of order
$2r$, so $[x^k]\B_{m,r}=0$ for $k<r$.
At $k=r$, the coefficient of $j^{2r}$ in $R_r(j)$ is
\[
 \sum_{\ell=0}^r\frac{1}{2^r\ell!(r-\ell)!}=\frac1{r!}.
\]
Thus $[x^r]\B_{m,r}=1/r!$, including $r=0$. This gives
the stated degree and monicity of $P_{m,r}$ directly, independently
of its zero distribution.

\subsection{A formal proof of the diagonal recurrence}
The diagonal recurrence can be obtained from the Bessel product
integral (see \cite{Zeng}); we first give a formal generating-function
proof to keep the Wronskian method independent of integral representations.
A short second derivation from the product integral is given in
Section~\ref{sec:limit}.

\begin{lemma}\label{lem:diag}
For $r\geq1$,
\begin{equation}\label{eq:diag}
 P_{m+1,r-1}(w)=
 \left(w+m+\tfrac12\right)P_{m,r}(w)-\frac w2P_{m,r}'(w).
\end{equation}
\end{lemma}
\begin{proof}
Put $\phi_n(w)=e^{-w}\theta_n(w)$ and let
$\D=w\,d/dw$. The elementary reverse Bessel relations are
\[
 \theta_{n+1}=(2n+1)\theta_n+w^2\theta_{n-1},\qquad
 \theta_n'=\theta_n-w\theta_{n-1}\quad(n\geq1).
\]
They follow by coefficient comparison from the definition of
$\theta_n$. With $\phi_0=e^{-w}$ and $\phi_1=(w+1)e^{-w}$, they give
\[
 \phi_{n+1}=(2n+1-\D)\phi_n\quad(n\geq0).
\]
Use the formal series
\[
 \Phi_m(w,z)=\sum_{j\geq0}\phi_{m+j}(w)\frac{z^j}{j!},
 \qquad H_m(w,z)=\Phi_m(w,z)\Phi_m(w,-z).
\]
The two relations above imply
\begin{align}
 (1-2z)\Phi_{m+1}(w,z)&=(2m+1-\D)\Phi_m(w,z),\label{eq:G1}\\
 (1-2z)\Phi_{m+2}(w,z)&=(2m+3)\Phi_{m+1}(w,z)
                         +w^2\Phi_m(w,z).\label{eq:G2}
\end{align}
Indeed, the factors linear in the summation index are accounted
for by $2z\partial_z$.

Suppress $w$ in the notation. Put
\[
 A=\Phi_{m+1}(z)\Phi_m(-z),\qquad
 B=\Phi_m(z)\Phi_{m+1}(-z).
\]
Then $\partial_z H_m=A-B$.
Equations \eqref{eq:G1} and \eqref{eq:G2} give
\begin{align*}
 \D(A-B)
 &=(4m+4)(A-B)\\
 &\quad -(1-2z)\Phi_{m+2}(z)\Phi_m(-z)
         +(1+2z)\Phi_m(z)\Phi_{m+2}(-z)
         -4zH_{m+1}\\
 &=(2m+1)(A-B)-4zH_{m+1}.
\end{align*}
It follows that
\[
 (2m+1-\D)\partial_zH_m=4zH_{m+1}.
\]
Now $F_{m,r}:=e^{-2w}P_{m,r}=r![z^{2r}]H_m(w,z)$ by
\eqref{eq:def}. Extracting the coefficient of $z^{2r-1}$ yields
\begin{equation}\label{eq:Fdiag}
 F_{m+1,r-1}=(m+\tfrac12-\tfrac12\D)F_{m,r}.
\end{equation}
Conjugating by $e^{2w}$ proves \eqref{eq:diag}.
All operations concern formal power series, so no convergence
hypothesis is needed.
\end{proof}

At $w=0$ we have
$P_{m+1,r-1}(0)=(m+\tfrac12)P_{m,r}(0)$.
Iterate at fixed $N=m+r$, observing that $P_{N,0}=\theta_N^2$.
Since $\theta_N(0)=(2N)!/(2^N N!)$, this proves the formula
\eqref{eq:p0}.

\subsection{A third-order differential equation}
For fixed $N$ and $0\leq m\leq N$, abbreviate $F_m=F_{m,N-m}$.

\begin{lemma}\label{lem:ode}
The function $F_m=e^{-2w}P_{m,N-m}$ satisfies
\begin{equation}\label{eq:EulerODE}
 \left\{\D(\D-4N-2)(\D-2m-1)
           -4w^2(\D-2N)\right\}F_m=0.
\end{equation}
Equivalently, away from $w=0$,
\begin{equation}\label{eq:ODE}
 F_m'''-\frac{4N+2m}{w}F_m''
 +\left(\frac{2m(4N+1)}{w^2}-4\right)F_m'
 +\frac{8N}{w}F_m=0.
\end{equation}
\end{lemma}
\begin{proof}
At $m=N$, $F_N=\phi_N^2$. The second-order equation for
$\phi_N$ is
\[
 \phi_N''-\frac{2N}{w}\phi_N'-\phi_N=0;
\]
it follows from the reverse Bessel relations above by
differentiation (the cases $N=0,1$ are immediate).
Differentiating its square gives \eqref{eq:ODE} for $m=N$.

Write $\mathcal L_m$ for the operator in braces in
\eqref{eq:EulerODE}. Since $\D w^2=w^2(\D+2)$ as an operator identity,
\begin{equation}\label{eq:intertwine}
 \mathcal L_{m+1}(\D-2m-1)=(\D-2m-3)\mathcal L_m.
\end{equation}
Suppose $\mathcal L_{m+1}F_{m+1}=0$. By \eqref{eq:Fdiag}
and \eqref{eq:intertwine},
$(\D-2m-3)\mathcal L_m F_m=0$.
Hence $\mathcal L_mF_m$ equals a constant times $w^{2m+3}$
on the positive real axis. On the other hand,
$\mathcal L_mF_m$ has the form $e^{-2w}$ times a polynomial,
so it tends to zero as $w\to+\infty$. The constant must be
zero. This proves \eqref{eq:EulerODE} by downward induction.
Expansion of the Euler operator gives \eqref{eq:ODE}.
\end{proof}

\section{The Wronskian identity and the independent stability proof}

\subsection{Evaluation of the Wronskian}
Let $F=F_{m,r}$, $P=P_{m,r}$, $N=m+r$ and $d=N+m$.
Since $\mathcal L_m$ is invariant under reflection $w\mapsto-w$,
both $F(w)$ and $F(-w)$ solve \eqref{eq:ODE}.
Define
\[
 W(w)=F(w)\frac{d}{dw}F(-w)-F'(w)F(-w).
\]
The exponential factors cancel, giving
\begin{equation}\label{eq:Wexp}
 W(w)=4P(w)P(-w)-P'(w)P(-w)-P(w)P'(-w).
\end{equation}
This is an even polynomial of degree $2d$ with leading coefficient
$4(-1)^d$.

For two solutions $f,g$ of $y'''+p y''+q y'+h y=0$,
their Wronskian $W=fg'-f'g$ satisfies
\begin{equation}\label{eq:exterior}
 W'''+2pW''+(p^2+p'+q)W'+(pq+q'-h)W=0.
\end{equation}
For example, writing $V=f'g''-f''g'$ gives
$W''=V-pW'-qW$ and $V'=-pV+hW$, which prove
\eqref{eq:exterior} by differentiation.

Substitute the coefficients of \eqref{eq:ODE} into
\eqref{eq:exterior}. After multiplication by $w^3$, the equation
factors in Euler notation as
\begin{equation}\label{eq:WODE}
 (\D-2m)(\D-4N-1)(\D-4N-2m-2)W
       =4w^2(\D-2d)W.
\end{equation}
One can check the factorization by using
$w^k (d/dw)^k=\D(\D-1)\cdots(\D-k+1)$.
Because $W$ is a nonzero even polynomial of degree $2d$,
its smallest exponent must be $2m$: the other indicial exponents
$4N+1$ and $4N+2m+2$ are respectively odd and larger than $2d$.

Write
\[
 W(w)=4(-1)^m w^{2m}S(-w^2)
\]
with $S$ monic of degree $N$. Put $z=-w^2$ and $E=z\,d/dz$.
Equation \eqref{eq:WODE} becomes
\[
 E(E+m-2N-\tfrac12)(E-2N-1)S=-z(E-N)S.
\]
If $S(z)=\sum_{k=0}^N c_k z^{N-k}$ with $c_0=1$,
coefficient comparison gives for $1\leq k\leq N$
\begin{equation}\label{eq:Srec}
 c_k=\frac{(N-k+1)(N+k)(r+k-\tfrac12)}{k}\,c_{k-1}.
\end{equation}
This proves $S=S_{N,r}$ as defined in \eqref{eq:S}, and
establishes \eqref{eq:Wr} in Theorem~\ref{thm:W}.
When $w=iy$ with $y\ne0$, its right side equals
$4y^{2m}S_{N,r}(y^2)>0$. If $P(iy)$ were zero, the left side
would vanish because $P(-iy)=\overline{P(iy)}$.
Consequently $P(iy)\ne0$, and division gives
\eqref{eq:logderivative}.

\subsection{No root crossing in a diagonal homotopy}
We now prove strict Hurwitz stability of $P_{m,r}$, independently
of generalized gamma convolutions.
The recurrence
\[
 Y_{n+1}(x)=(2n+1)xY_n(x)+Y_{n-1}(x),
 \qquad Y_0(x)=1,\quad Y_1(x)=1+x,
\]
implies strict Hurwitz stability of $Y_n$. For $\Rea x\geq0$,
the ratios $Y_{n+1}(x)/Y_n(x)$ have positive real part by induction,
using
$\Rea(1/z)>0$ when $\Rea z>0$. The reverse polynomial
$\theta_n$ has the same strict stability property by reciprocation.
Thus $P_{N,0}=\theta_N^2$ is strictly Hurwitz stable.

Suppose $r\geq1$ and $P_{m+1,r-1}$ is already known to be
strictly Hurwitz stable. Consider
\[
 H_\tau(w)=
 (w+m+\tfrac12)P_{m,r}(w)-\frac{\tau w}{2}P_{m,r}'(w),
 \qquad 0\leq\tau\leq1.
\]
These are monic polynomials of degree $d+1$ with continuous
coefficients. Theorem~\ref{thm:W} and \eqref{eq:p0} give
$P_{m,r}(iy)\ne0$ for every real $y$. For $y\ne0$,
\begin{equation}\label{eq:cross}
 \Ima\frac{H_\tau(iy)}{P_{m,r}(iy)}
 =y\left(1-\frac{\tau}{2}
               \Rea\frac{P_{m,r}'(iy)}{P_{m,r}(iy)}\right).
\end{equation}
By \eqref{eq:logderivative}, the factor in parentheses is
strictly positive for every $0\leq\tau\leq1$.
At $y=0$, $H_\tau(0)=(m+\tfrac12)P_{m,r}(0)>0$.
Hence no member of this family has a zero on the imaginary axis.

The roots of a fixed-degree monic polynomial with continuous
coefficients vary continuously as a multiset; they are uniformly
bounded on the compact parameter interval. It follows that
the number of zeros of $H_\tau$ in the open right half-plane
is constant. At $\tau=1$ we have
$H_1=P_{m+1,r-1}$, by \eqref{eq:diag}, so this number is zero.
At $\tau=0$ we have
$H_0=(w+m+\tfrac12)P_{m,r}$. The extra linear factor
has a negative real zero. Therefore $P_{m,r}$ has no zeros in
the closed right half-plane. Downward induction along each
diagonal $m+r=N$ proves strict stability for every $m,r$.

\subsection{A uniform zero-free strip}
The positive Wronskian identity yields more than strict stability.
Let the zeros of $P=P_{m,r}$ be $\alpha_j=-a_j+i b_j$,
with $a_j>0$, counted with multiplicity. Then
\begin{equation}\label{eq:poisson}
 \Rea\frac{P'(iy)}{P(iy)}
 =\sum_{j=1}^{d}\frac{a_j}{a_j^2+(y-b_j)^2}
 \leq2\qquad(y\in\R).
\end{equation}
The bound holds for $y\ne0$ by \eqref{eq:logderivative}
and at zero by continuity.

For a zero $-a+i b$ of multiplicity $\ell$, set $y=b$:
the corresponding terms alone sum to $\ell/a$.
Consequently
\begin{equation}\label{eq:multgap}
 a\geq\ell/2.
\end{equation}
If $d\geq2$, a simple zero has $a>1/2$ because the other
terms in \eqref{eq:poisson} are strictly positive; a multiple
zero has $a\geq1$. The only degree-one case is
$P_{0,1}(w)=w+2$. This proves \eqref{eq:gap} in every
nonconstant case. Inversion $x=1/\alpha$ gives
$\Rea x=\Rea\alpha\,|x|^2<-|x|^2/2$,
which is equivalent to \eqref{eq:disk}.
Together with the exact order of vanishing at zero,
this completes the proof of Theorem~\ref{thm:main}.

\begin{remark}
Estimate \eqref{eq:multgap} also implies the smaller closed disk
$|x+1/\ell|\leq1/\ell$ for a nonzero zero of multiplicity $\ell$.
For $r=0$, the square $P_{m,0}=\theta_m^2$ recovers a stronger
bound than the general disk \eqref{eq:disk}. For $m=0$,
the preliminary note \cite{Zeng} gives a separate, sharper
degree-dependent strip by a Laguerre convolution.
The uniform constant $1/2$ in \eqref{eq:gap} is not asserted
to be optimal; see Section~\ref{sec:limit}.
\end{remark}

\section{The explicit Thorin density}\label{sec:thorin}

A generalized gamma convolution (GGC) is a weak limit of distributions
of sums of independent gamma variables \cite{BondessonBook,Bondesson}.
The probability representation of Section~\ref{sec:limit} will establish
the GGC property using multiplicative closure. In the polynomial case,
the explicit Wronskian gives an independent derivation and identifies
the Thorin measure itself.

Let $\Omega=\C\setminus(-\infty,0]$, use the principal square root,
and put
\[
 L(s)=\frac{e^{-2\sqrt s}P_{m,r}(\sqrt s)}{P_{m,r}(0)}.
\]
It is nonzero and analytic on $\Omega$ by Theorem~\ref{thm:main}
and $L(0^+)=1$.

\begin{theorem}[Thorin measure]\label{thm:density}
With $N=m+r$, the function $L$ has the Thorin representation
\begin{equation}\label{eq:Thorin}
 L(s)=\exp\left(-\int_0^\infty
                      \log(1+s/t)\,\omega_{m,r}(t)\,dt\right)
 \qquad(s\in\Omega),
\end{equation}
where the principal logarithm is understood, the drift is zero,
and the density is the explicit positive function
\begin{equation}\label{eq:density}
 \displaystyle
 \omega_{m,r}(t)=
 \frac{t^{m-\frac12}}{\pi}\,
 \frac{S_{N,r}(t)}{|P_{m,r}(i\sqrt t)|^2},
 \qquad t>0.
\end{equation}
\end{theorem}
\begin{proof}
The logarithmic derivative is
\[
 h(s)=-\frac{L'(s)}{L(s)}
 =\frac{1}{\sqrt s}\left(1-\frac{P'(\sqrt s)}{2P(\sqrt s)}\right),
 \qquad P=P_{m,r}.
\]
The polynomial has no zeros in the closed right half-plane, so
$h$ admits continuous boundary values on either side of the
negative real axis away from zero. By \eqref{eq:logderivative},
\begin{align*}
 -\frac1\pi\Ima h(-t+i0)
 &=\frac{1}{\pi\sqrt t}
        \left(1-\frac12\Rea\frac{P'(i\sqrt t)}{P(i\sqrt t)}\right)\\
 &=\frac{t^{m-\frac12}}{\pi}
          \frac{S_{N,r}(t)}{|P(i\sqrt t)|^2}.
\end{align*}
This is strictly positive by \eqref{eq:S}.
Moreover $h(s)=O(|s|^{-1/2})$ both at the origin and at infinity,
uniformly in the slit plane near these two ends. This follows
from $P(0)>0$ and $P'(w)/P(w)=d/w+O(w^{-2})$ at infinity.

Apply the Cauchy integral formula to $h$ on a keyhole contour
about $(-\infty,0]$. The contributions of the small and large
circles vanish by these bounds. The two boundary values are
complex conjugates; subtracting them gives
\begin{equation}\label{eq:stieltjes}
 h(s)=\int_0^\infty\frac{\omega_{m,r}(t)}{s+t}\,dt.
\end{equation}
Uniqueness of the Stieltjes transform identifies the measure
as the displayed density, with no singular part and no constant drift.

As $t\downarrow0$, $\omega_{m,r}(t)$ is asymptotic to
$S_{N,r}(0)t^{m-1/2}/(\pi P(0)^2)$.
As $t\to\infty$, its asymptotic value is $1/(\pi\sqrt t)$.
Consequently the integral of $|\log t|\,\omega$ near zero
and that of $t^{-1}\omega$ near infinity are finite.
Integrating \eqref{eq:stieltjes} on the positive real axis,
using $L(0^+)=1$ and Tonelli's theorem, gives
\eqref{eq:Thorin}. Both sides extend analytically to
$\Omega$ by the stated integrability, so the identity
holds on all of $\Omega$.
\end{proof}

In particular the GGC structure for the polynomial parameters
has an alternative derivation from the positive algebraic
Wronskian and elementary complex analysis. Indeed, approximate the
positive measure in \eqref{eq:Thorin} by finite atomic measures
on compact intervals in $(0,\infty)$ and then exhaust the positive
axis. Each atomic Thorin measure gives the Laplace transform of a
sum of independent gamma variables; the integrability conditions
and continuity at zero justify the weak limit.

\begin{corollary}[Quantitative modulus inequality]\label{cor:mod}
For $\Rea w\geq0$,
\[
 |P_{m,r}(w)|\geq
 e^{2(\Rea w-|w|)}P_{m,r}(|w|)>0.
\]
Equality in the first inequality holds if and only if $w$ is real
and nonnegative. For $R_{m,r}(x)=x^{-r}\B_{m,r}(x)$ and
$x\ne0$ with $\Rea x\geq0$,
\[
 |R_{m,r}(x)|\geq
 \exp\left(\frac{2(\Rea x-|x|)}{|x|^2}\right)R_{m,r}(|x|)>0,
\]
with strict inequality for nonreal $x$.
\end{corollary}
\begin{proof}
For $\Rea w>0$ the logarithm of the ratio in the first
inequality, by \eqref{eq:Thorin}, equals
\[
 \int_0^\infty
       \log\frac{t+|w|^2}{|t+w^2|}\,\omega_{m,r}(t)\,dt.
\]
The triangle inequality makes the integrand nonnegative;
it is strictly positive for nonreal $w$.
For a nonzero imaginary-axis point $w=iy$, use continuity
of the polynomials, and retain only an interval of integration
bounded away from $t=y^2$ (for instance $[2y^2,3y^2]$).
On that interval the limiting integrand is strictly positive,
so strictness survives the limit from the open half-plane.
At $w=0$ equality is immediate.
The second inequality follows by taking $w=1/x$ in the first.
\end{proof}

\section{GGCs and all real parameters}

We now use the classical fact that a hyperbolically completely
monotone (HCM) density determines a GGC \cite{BondessonBook},
together with Bondesson's \cite{Bondesson} theorem that
the class of GGC laws is closed under independent multiplication.
This leads to a wider nonpolynomial theorem and, in particular, an
independent probabilistic proof of the discrete stability result. A density $f$ on $(0,\infty)$ is HCM if,
for each $d>0$, the function $f(dv)f(d/v)$ is completely monotone
as a function of $v+v^{-1}>2$.

\begin{lemma}[Inverse gamma times inverse beta]\label{lem:GGC}
Suppose that $V$ and $U$ are independent with laws
$\Gamma(A,1)$ (shape $A$ and rate one) and $\Beta(B,C)$,
respectively, where $A,B,C>0$. Then $X=1/(VU)$ is GGC.
Its Laplace transform $L_X(s)$ extends to $\Omega$ and satisfies
\begin{equation}\label{eq:modL}
 |L_X(s)|\geq L_X(|s|)>0\qquad(s\in\Omega).
\end{equation}
The first inequality is strict unless $s$ is positive real.
\end{lemma}
\begin{proof}
The density of $V^{-1}$ is proportional to
$x^{-A-1}e^{-1/x}$, so for fixed $d>0$ the product of its
values at $dv,d/v$ is proportional to
$\exp(-(v+v^{-1})/d)$. It is completely monotone in
$v+v^{-1}>2$. Thus the inverse-gamma density is HCM.
Likewise, $Z=U^{-1}-1$ has density proportional to
$x^{C-1}(1+x)^{-B-C}$, whose hyperbolic product is
proportional to $(1+d^2+d(v+v^{-1}))^{-B-C}$.
Hence $Z$ is GGC. The constant $1$ is a weak limit of gamma
laws of shape and rate $k$ as $k\to\infty$, so $U^{-1}=1+Z$
is GGC by convolution closure.
Multiplicative closure gives the assertion for $X$.

The Thorin representation of its Laplace transform is
\[
 L_X(s)=\exp\left(-\eta s-\int_0^\infty
                             \log(1+s/t)\,\mathcal U(dt)\right),
\]
where $\eta\geq0$ and $\mathcal U$ is a locally finite positive measure
satisfying the usual integrability conditions
\[
 \int_0^1|\log t|\,\mathcal U(dt)<\infty,
 \qquad \int_1^\infty t^{-1}\mathcal U(dt)<\infty.
\]
These conditions give an analytic, finite exponent on $\Omega$.
Use $\Rea s\leq|s|$ and $|1+s/t|\leq1+|s|/t$ to
deduce \eqref{eq:modL}. Since $X$ is nondegenerate,
$\mathcal U$ is nonzero; the latter triangle inequality
is strict for $s$ not on the positive real ray.
\end{proof}

\begin{theorem}[Full real-parameter integral]\label{thm:integral}
For every real $\nu$, every real $r>-1/2$, and every $\Rea w>0$,
define
\[
 I_{\nu,r}(w)=\int_0^\infty
              K_\nu(2w\cosh t)\sinh^{2r}t\,dt
\]
using the principal branch of the modified Bessel function.
Then
\begin{equation}\label{eq:full}
 |I_{\nu,r}(w)|\geq I_{\nu,r}(|w|)>0.
\end{equation}
If $|\nu|>\max(0,2r)$ or $2r>|\nu|$, the first inequality
is strict for nonreal $w$.
More precisely, in those two respective regimes set
\[
\begin{array}{c|c|c|c|c}
 \text{Regime}&\kappa&A&B&C\\ \hline
 |\nu|>\max(0,2r)&|\nu|&|\nu|&|\nu|/2-r&r+1/2\\
 2r>|\nu|&2r&r+|\nu|/2&r-|\nu|/2&(|\nu|+1)/2.
\end{array}
\]
With $V\sim\Gamma(A,1)$, $U\sim\Beta(B,C)$ independent,
let
\begin{equation}\label{eq:Kprob}
 C_{\nu,r}=\frac{\Gamma(r+\frac12)\Gamma(A)\Gamma(B)}
                         {4\Gamma(B+C)}.
\end{equation}
Then
\begin{equation}\label{eq:allprob}
 w^\kappa I_{\nu,r}(w)=C_{\nu,r}L_{1/(VU)}(w^2),
\end{equation}
where the right-hand side is interpreted by analytic continuation.
\end{theorem}
\begin{proof}
For positive real $w$ the integrand is positive. For
$p>\max(|\nu|,2r)$, the Mellin transform of $K_\nu$
\cite[10.43.19]{DLMF} and the substitution $u=\sech^2t$ give
\begin{align}
 \int_0^\infty w^{p-1}I_{\nu,r}(w)\,dw
 &=\frac14\Gamma\left(\frac{p+\nu}{2}\right)
              \Gamma\left(\frac{p-\nu}{2}\right)
       \int_0^\infty \cosh^{-p}t\,\sinh^{2r}t\,dt\notag\\
 &=\frac18
   \frac{\Gamma((p+\nu)/2)\Gamma((p-\nu)/2)
         \Gamma(p/2-r)\Gamma(r+1/2)}
        {\Gamma(p/2+1/2)}.
 \label{eq:Mellin}
\end{align}
All exchanges are valid by Tonelli's theorem.
Take $\kappa$ as in the table. Among the three gamma arguments
shifted by $\kappa/2$ in \eqref{eq:Mellin},
one becomes $p/2$ and the other two become $p/2+A,p/2+B$.
The denominator becomes $\Gamma(p/2+B+C)$.
Direct integration of the independent gamma and beta densities
gives
\[
 \int_0^\infty w^{p-1}\E e^{-w^2/(VU)}\,dw
 =
 \frac{\Gamma(p/2)\Gamma(A+p/2)\Gamma(B+p/2)\Gamma(B+C)}
      {2\Gamma(A)\Gamma(B)\Gamma(B+C+p/2)}.
\]
Comparing with \eqref{eq:Mellin} at $p+\kappa$ proves
\eqref{eq:allprob} for positive real $w$ by uniqueness of the
Mellin transform. More explicitly, both transforms converge
absolutely for $\Rea p>0$; equality extends to that half-plane
and Fourier uniqueness on a vertical line gives the identity
for the continuous functions.

For complex $w$ with positive real part, the integral is
holomorphic by locally uniform domination using
\[
 |K_\nu(2w\cosh t)|\leq K_\nu(2\Rea w\,\cosh t),
\]
which follows from the standard real-order $K$ integral
\cite[10.32.9]{DLMF}. At zero in $t$, $\sinh^{2r}t$ is
integrable precisely when $r>-1/2$; at infinity the dominating
Bessel function decays exponentially in $\cosh t$.
The right-hand side of \eqref{eq:allprob} is analytic on
the same half-plane by Lemma~\ref{lem:GGC}. The identity theorem
proves \eqref{eq:allprob} there. Since $\kappa$ is real,
$|w^\kappa|=|w|^\kappa$, and \eqref{eq:full} follows from
\eqref{eq:modL}.

The remaining cases are $|\nu|=2r\geq0$ and $\nu=0,r<0$.
Approximate $|\nu|$ by $|\nu|+\varepsilon$ with $r$ fixed.
For each fixed $w$ in the open half-plane, dominated convergence
of the integral follows from the same estimate, using the bound
$K_M(2\Rea w\cosh t)$ for $|\nu|\leq M$ in a compact interval.
Pass to the limit in \eqref{eq:full}. The right side
$I_{\nu,r}(|w|)$ is strictly positive by its defining real
integral. No claim of a normalized GGC law at the critical
parameters is needed.
\end{proof}

The two rows of the table correspond to distinct normalizations
at the origin. The limiting argument includes their common boundary
and the case of vanishing Bessel order.

\begin{corollary}[Extended expressions in real Bessel orders]\label{cor:real}
For $\sigma\in\R$ and integer $r\geq0$, set
\[
 \mathcal K_{\sigma,r}(w)=
 \sum_{j=0}^{2r}\frac{(-1)^j}{j!(2r-j)!}
        K_{\sigma+j}(w)K_{\sigma+2r-j}(w).
\]
Then $|\mathcal K_{\sigma,r}(w)|\geq
\mathcal K_{\sigma,r}(|w|)>0$ whenever $\Rea w\geq0$, $w\ne0$.
\end{corollary}
\begin{proof}
The classical product formula \cite[10.32.17]{DLMF} gives
\[
 \mathcal K_{\sigma,r}(w)=
 \frac{2^{2r+1}}{(2r)!}\,I_{2\sigma+2r,r}(w).
\]
Indeed,
$\sum_{j=0}^{2r}(-1)^j\cosh((2j-2r)t)/(j!(2r-j)!)
=(2\sinh t)^{2r}/(2r)!$ by the binomial theorem.
Apply Theorem~\ref{thm:integral} in the open right half-plane.
On the imaginary axis away from zero, the finite sum of
principal-branch $K$ functions is continuous; passage to the
limit proves the bound there. The integral itself is not
required to converge on the axis.
\end{proof}

\section{The probability representation and large order}\label{sec:limit}

For the polynomial parameters set $N=m+r$ and
$\sigma=m+1/2$. The half-integer relation
\[
 Y_n(1/w)=\sqrt{2w/\pi}\,e^w K_{n+1/2}(w)
\]
and the product formula in Corollary~\ref{cor:real} give, for
positive real $w$,
\[
 P_{m,r}(w)=\frac{r!2^{2r+2}}{\pi(2r)!}
                 w^{2N+1}e^{2w}I_{2N+1,r}(w).
\]
The first row of Theorem~\ref{thm:integral} gives the probability
identity
\begin{equation}\label{eq:polyprob}
 \frac{e^{-2w}P_{m,r}(w)}{P_{m,r}(0)}
 =\E e^{-w^2/(VU)},\qquad
 V\sim\Gamma(2N+1,1),\quad
 U\sim\Beta(m+\tfrac12,r+\tfrac12),
\end{equation}
where $V,U$ are independent. The constants agree with
\eqref{eq:p0}; the identity extends analytically to $\Rea w>0$
as stated in the theorem.

\begin{proof}[Second proof of strict stability]
Lemma~\ref{lem:GGC} and \eqref{eq:polyprob} give, throughout the open
right half-plane,
\[
 |P_{m,r}(w)|\geq
 e^{2(\Rea w-|w|)}P_{m,r}(|w|)>0.
\]
The right-hand side is positive, since the probability representation
at the positive real argument $|w|$ is strictly positive.
It remains positive on taking the limit to a nonzero point of the
imaginary axis, by continuity of the polynomial. At zero use
\eqref{eq:p0}. This proves strict stability of $P_{m,r}$ and,
by reciprocation, of $x^{-r}\B_{m,r}(x)$ without using the
Wronskian identity or the homotopy.
\end{proof}

\begin{remark}[An integral derivation of the diagonal recurrence]
For fixed $N=m+r$, put $I_r(w)=I_{2N+1,r}(w)$ and
$C_r=r!2^{2r+2}/(\pi(2r)!)$. For $w>0$ the product integral reads
$P_{m,r}=C_r w^{2N+1}e^{2w}I_r$. Differentiation under the
integral and integration by parts, using
$w\partial_w K_{2N+1}(2w\cosh t)=\coth t\,\partial_t K_{2N+1}(2w\cosh t)$,
give for integer $r\geq1$
\[
 wI'_r(w)=-2rI_r(w)-(2r-1)I_{r-1}(w).
\]
The boundary term at $t=0$ vanishes because
$\cosh t\,\sinh^{2r-1}t=O(t^{2r-1})$, and that at infinity
vanishes by exponential decay. As $C_{r-1}/C_r=(2r-1)/2$,
substitution yields \eqref{eq:diag}. This is the integral
counterpart of the formal proof in Section~\ref{sec:diag}.
\end{remark}

For $0\leq k\leq m$, the inverse moments in \eqref{eq:polyprob}
are finite and satisfy
\[
 \E[(VU)^{-k}]=
 \frac{\Gamma(2N+1-k)\Gamma(m+\frac12-k)\Gamma(N+1)}
      {\Gamma(2N+1)\Gamma(m+\frac12)\Gamma(N+1-k)}.
\]
The finite inverse moments justify Taylor expansion on the positive
real $s$-axis through degree $m$. Comparing with the entire function
$e^{-2w}P(w)/P(0)$ at $s=w^2$ gives
\[
 [w^{2k}]\frac{e^{-2w}P(w)}{P(0)}=
 \frac{(-1)^k}{k!}\E[(VU)^{-k}],\qquad 0\leq k\leq m,
\]
and all odd coefficients through degree $2m$ vanish.
For example, for $m\geq1$, the nonzero zeros
$x_1,\ldots,x_d$ of $\B_{m,r}$ satisfy
\[
 \sum_{j=1}^{d}x_j=-2,\qquad
 \sum_{j=1}^{d}x_j^2=\frac{2}{2m-1}.
\]
Indeed the logarithm of the normalized polynomial has
linear coefficient $2$ and quadratic coefficient
$-\E(VU)^{-1}=-1/(2m-1)$; compare coefficients of
$\sum_j\log(1-w x_j)$.

\begin{theorem}[Fixed starting index, large order]\label{thm:limit}
For each fixed integer $m\geq0$, as $r\to\infty$,
\begin{equation}\label{eq:limit}
 \frac{P_{m,r}(w)}{P_{m,r}(0)}
 \longrightarrow
 e^{(2-\sqrt2)w}\frac{\theta_m(\sqrt2\,w)}{\theta_m(0)}
\end{equation}
locally uniformly for $w\in\C$.
The $m$ zeros of the limiting polynomial factor, counted with
multiplicity, attract exactly $m$ zeros of the reciprocal polynomials;
all remaining zeros escape every fixed compact set.
\end{theorem}
\begin{proof}
Use independent gamma variables $G_b,G_c,V$, where
$b=m+1/2$, $c=r+1/2$ and $V$ has the shape $2N+1$ of
\eqref{eq:polyprob}. Then $U=G_b/(G_b+G_c)$ has the indicated
beta law independently of $V$.
As $r\to\infty$, $V/(2N+1)$ and $G_c/c$ converge
in probability to $1$, by the gamma variance.
Consequently $VU$ converges in distribution to $2G_b$.
For positive real $w$, bounded-continuous convergence in
\eqref{eq:polyprob} gives
\[
 \frac{e^{-2w}P_{m,r}(w)}{P_{m,r}(0)}
 \longrightarrow \E e^{-w^2/(2G_b)}
 =e^{-\sqrt2 w}\frac{\theta_m(\sqrt2\,w)}{\theta_m(0)}.
\]
The last equality is the elementary inverse-gamma Laplace
transform in terms of $K_b$, followed by its half-integer formula.

Every $P_{m,r}$ has strictly positive coefficients: it is
monic, real, and strictly Hurwitz stable, so its real linear
and conjugate quadratic factors have positive coefficients.
For each fixed $R>0$ the normalized polynomials are therefore
bounded on $|w|\leq R$ by their values at $R$, which converge.
They form a normal family. The identity theorem makes every
locally uniform subsequential limit equal to the displayed
entire limit; hence the entire sequence converges locally
uniformly. The assertion on zeros follows from Rouch\'e's
theorem on compact contours disjoint from the limiting zeros.
\end{proof}

For $m=1$ the limiting function is
$e^{(2-\sqrt2)w}(1+\sqrt2\,w)$.
In particular there is a real zero of $P_{1,r}$ converging to
$-1/\sqrt2$ (the limiting zero is simple and the coefficients
are real). Define the best universal reciprocal gap by
\[
 c_*=\inf\{-\Rea\alpha:\ P_{m,r}(\alpha)=0,\ m,r\geq0,\
                                      2m+r\geq1\}.
\]
Theorem~\ref{thm:main} and \eqref{eq:limit} prove
\begin{equation}\label{eq:opt}
 \frac12\leq c_*\leq\frac1{\sqrt2}.
\end{equation}
Determining the exact optimal gap is a natural remaining
problem. The bound $1/\sqrt2$ is a limiting obstruction,
not a proved uniform lower bound.

\section{Connection with strong Tur\'an stability and Hankel moments}

The explicit polynomial $S_{N,r}$ also leads to a moment argument
for squared Bessel moduli, and hence to strong (two-index) Tur\'an
expressions rather than only the extended alternating expressions.

For fixed real $r\geq0$, $t\in\R$, consider
\[
 A_{n,r}(t)=\sum_{k=0}^n
                  \frac{(n+k)!}{(n-k)!}
                  \frac{(r+\frac12)_k}{k!}t^{2k}.
\]
For $t\ne0$, $A_{n,r}(t)=t^{2n}S_{n,r}(1/t^2)$
with $S$ given by \eqref{eq:S} for $N=n$.
The Legendre expansion
\[
 {\sf P}_n(1+2z)=\sum_{k=0}^n
                 \frac{(n+k)!}{(n-k)!(k!)^2}z^k
\]
shows that $A_{n,r}(t)=\E[{\sf P}_n(1+2t^2UV)]$, where
$U,V$ are independent gamma variables of shapes $r+1/2,1$
and rate one. Laplace's integral for the Legendre polynomial
gives a positive moment representation: conditionally on
$T=t^2UV$, take the random variable
\[
 Z=1+2T+2\sqrt{T(T+1)}\cos\vartheta,\qquad
 \vartheta\ \text{uniform on }[0,\pi].
\]
It is strictly positive for every $T\geq0$, and
$A_{n,r}(t)=\E[Z^n]$. If $t\ne0$, the support is infinite.
Thus the Hankel matrix $(A_{i+j,r}(t))$ is strictly totally
positive for fixed $r\geq0$ and real $t\ne0$ (use the integral
formula for its minors with ordered positive nodes and the
two generalized Vandermonde determinants). In particular
the sequence is strictly log-convex.

For $r=0$ the Wronskian identity recovers the classical squared
modulus formula
\begin{equation}\label{eq:ordinarymod}
 |Y_n(it)|^2=A_{n,0}(t).
\end{equation}
Here is one quick derivation: the two solutions
$\phi_n(w),\phi_n(-w)$ of
$\phi''-2n\phi'/w-\phi=0$ have Wronskian
$2(-1)^n w^{2n}$, by Abel's identity and the monicity of
$\theta_n$. The Wronskian of their squares is twice their
product times that Wronskian. Comparing with \eqref{eq:Wr}
at $m=N=n,r=0$ gives
$\theta_n(w)\theta_n(-w)=S_{n,0}(-w^2)$,
which is \eqref{eq:ordinarymod} after reciprocation.

As an application (cf. \cite{Zeng}), if
distinct partitions $\lambda,\mu$ of the same integer satisfy
$\lambda\succeq\mu$ in dominance order, then
\[
 \frac{\prod_iY_{\lambda_i}(x)-\prod_iY_{\mu_i}(x)}{x}
\]
is strictly Hurwitz stable. Indeed, strict log-convexity of
\eqref{eq:ordinarymod} gives a strictly larger product of
moduli for $\lambda$ than $\mu$ on the imaginary axis away
from zero, by majorization. Since the $Y_n$ are Hurwitz stable,
the ratio of the products (the smaller divided by the larger)
is analytic in the right half-plane. At infinity its limiting
value is strictly less than one, because the leading coefficients
$(2n-1)!!$ are strictly log-convex in $n$. Apply the maximum
modulus principle on right half-disks. The zero at the origin
is simple since the linear coefficient of the difference
is $(\sum_i\lambda_i^2-\sum_i\mu_i^2)/2>0$.
This proves the assertion and explains how the moment and
Wronskian approaches complement each other.

\section*{Examples and exact consistency checks}
The first instances illustrate the order of the zero at the origin
and the reciprocal normalization:
\[
\begin{array}{c c l l}
\toprule
m&r&\B_{m,r}(x)/x^r&P_{m,r}(w)\\
\midrule
0&1&1+2x&w+2\\
0&2&\tfrac12+\tfrac{13}{4}x+6x^2&w^2+\tfrac{13}{2}w+12\\
1&1&1+6x+12x^2+6x^3&w^3+6w^2+12w+6\\
\bottomrule
\end{array}
\]
The accompanying program \texttt{verify\_bessel\_wronskian.py}
provides an independent check of the defining alternating sums
and the derived formulas, using only exact integer and rational
arithmetic. It clears the common denominator $(2r)!/r!$
from $P_{m,r}$. For $0\leq m\leq24$ and $0\leq r\leq12$,
the recorded run passed all 325 degree, monicity and constant
checks, all 325 Euler differential equations \eqref{eq:EulerODE},
all 325 Wronskian identities \eqref{eq:Wr}, all 300
applicable diagonal recurrences \eqref{eq:diag}, and all 8125
Taylor coefficient identities for the finite inverse moments in
\eqref{eq:polyprob}.
The script and its run log are supplementary checks;
none of the proofs above requires finite coefficient, numerical,
or Routh--Hurwitz testing.

\section*{Acknowledgments}
The authors thank Ming-Jian Ding for mathematical correspondence.
Large language models (GPT-6 and GPT-6.2, via ChatGPT) assisted
with proof exploration, symbolic checks, testing algorithmic
implementations, drafting and verification scripts. The authors are responsible for the
mathematical content and the final text.

\end{document}